\documentclass[11pt,a4paper]{article}

\usepackage[utf8]{inputenc}
\usepackage[T1]{fontenc}
\usepackage[margin=2.5cm]{geometry}
\usepackage{amsmath,amssymb,amsthm,mathtools}
\usepackage{enumitem}
\usepackage{authblk}
\usepackage{xcolor}

\usepackage[colorlinks=true,linkcolor=blue,citecolor=blue,urlcolor=blue]{hyperref}

\newtheorem{theorem}{Theorem}[section]
\newtheorem{lemma}[theorem]{Lemma}
\newtheorem{proposition}[theorem]{Proposition}
\newtheorem{corollary}[theorem]{Corollary}

\newcommand{\arxiv}[2]{\href{https://arxiv.org/abs/#1}{\texttt{arXiv:#1}} \texttt{[#2]}}
\newcommand{\doi}[1]{\url{https://doi.org/#1}}

\newcommand{\Circ}{\operatorname{Circ}}
\newcommand{\Rcyc}{R_{\mathrm{cyc}}}
\newcommand{\Mnest}[1]{M_{#1}^{\mathrm{nest}}}

\title{Multicolor cyclic Ramsey numbers of nested matchings}

\author[1]{Ivan Damnjanović\thanks{Corresponding author. Email address: \texttt{ivan.damnjanovic@turing.mi.sanu.ac.rs}.}}
\author[2]{Abhijay Gupta\thanks{Email address: \texttt{tech.abhy08@gmail.com}.}}
\author[3]{Jon A.~Maccarello\thanks{Email address: \texttt{jon.maccarello@gmail.com}.}}

\affil[1]{Mathematical Institute of the Serbian Academy of Sciences and Arts, Belgrade, Serbia}
\affil[2]{Independent researcher, Cupertino, CA, United States}
\affil[3]{Independent researcher, East Setauket, NY, United States}

\date{}

\begin{document}

\maketitle

\begin{abstract}
We consider all graphs to have vertex sets of the form $\{0, 1, 2, \ldots, n-1\}$ for some $n \in \mathbb{N}$. For $k \in \mathbb{N}$ and graphs $H_1, H_2, \ldots, H_k$, the \emph{cyclic Ramsey number} $\Rcyc(H_1, H_2, \ldots, H_k)$ is the smallest $n \in \mathbb{N}$ such that every $k$-edge-coloring of $K_n$ contains a monochromatic copy of $H_j$ in color~$j$ for some $j \in \{1, 2, \ldots, k\}$, with the vertices appearing in the same cyclic order as in $H_j$. For even $n \geqslant 2$, the \emph{nested matching} $\Mnest{n}$ of order $n$ is the $1$-regular graph in which each vertex $v$ is adjacent to $n - 1 - v$. We prove that
\[
    \Rcyc(\Mnest{a_1}, \Mnest{a_2}, \ldots, \Mnest{a_k}) = 1 + \left\lfloor \frac{\sigma + 1 + \sqrt{(\sigma + 1)^2 - 4t(t-1)}}{2} \right\rfloor
\]
for any $k \in \mathbb{N}$ and any even $a_1, a_2, \ldots, a_k \geqslant 2$, where $\sigma \coloneqq \sum_{j=1}^k (a_j - 2)$ and $t$ is the number of integers among $a_1, a_2, \ldots, a_k$ that are divisible by four.
\end{abstract}



\section{Introduction}

Ramsey's theorem \cite{Ramsey1930} states that for any $k \in \mathbb{N}$ and any graphs $H_1, H_2, \ldots, H_k$, if the edges of a sufficiently large complete graph are colored with colors from $\{1, 2, \ldots, k\}$, then there is a monochromatic copy of $H_j$ in color $j$ for some $j \in \{1, 2, \ldots, k\}$. The minimum order of a complete graph with this property is the \emph{Ramsey number} $R(H_1, H_2, \ldots, H_k)$, and determining these numbers is one of the central problems in Ramsey theory. In recent years, considerable attention has been devoted to the ordered Ramsey numbers, where the vertex set of each graph is linearly ordered and the monochromatic copies are required to preserve this order. Their systematic study was initiated independently by Balko, Cibulka, Král and Kynčl \cite{BalCiKralKyncl2015, BalCiKralKyncl2020}, and Conlon, Fox, Lee and Sudakov \cite{ConFoxLeeSu2017}; see also the survey \cite{Balko2026} by Balko.

In the present paper, we study the cyclic Ramsey numbers $\Rcyc(H_1, H_2, \ldots, H_k)$, where the vertex sets of the graphs $H_1, H_2, \ldots, H_k$ are cyclically ordered and the monochromatic copies are required to preserve the cyclic order. These numbers were defined in \cite{BaDamSteSto2026}, together with the reflective and dihedral Ramsey numbers; see also \cite{DamDjor2026}. However, they are closely related to an older concept. A graph whose vertices are cyclically ordered is also known as a convex geometric graph, so the cyclic Ramsey numbers are precisely the Ramsey numbers of convex geometric graphs, provided that the monochromatic copies are not allowed to reverse the cyclic order. In this setting, Jayawardene, Rousseau and Harborth \cite{JayRouHar2017} determined the Ramsey numbers of certain paths and stars, while Brass, Károlyi and Valtr \cite{BraKaVal2003} developed the corresponding Turán-type extremal theory.

For any even $n \geqslant 2$, the \emph{nested matching} $\Mnest{n}$ is the $1$-regular graph whose vertices are $v_0, v_1, \ldots, v_{n-1}$, in this cyclic order, and whose edges are $v_j v_{n - 1 - j}$ for $j \in \{0, 1, \ldots, \frac{n}{2} - 1\}$. Here, we study the multicolor cyclic Ramsey numbers of nested matchings, i.e., the numbers $\Rcyc(\Mnest{a_1}, \Mnest{a_2}, \ldots, \Mnest{a_k})$ for any $k \in \mathbb{N}$ and any even $a_1, a_2, \ldots, a_k \geqslant 2$. We mention in passing that the analogous problem for linear orders was investigated by Barát, Gyárfás and Tóth~\cite{BaGyarToth2024}. The cyclic Ramsey numbers of nested matchings have already been determined in several special cases. The case when $k = 2$ and at most one of the integers $a_1$ and $a_2$ is divisible by four was settled in \cite{BaDamSteSto2026}. This result was then extended to any $k \in \mathbb{N}$ in \cite{DamFurMacMe2026}.

\begin{theorem}[{\cite[Theorem~1.5]{DamFurMacMe2026}}]\label{thm:at_most_one}
Let $k \in \mathbb{N}$ and let $a_1, a_2, \ldots, a_k \geqslant 2$ be even integers such that at most one of them is divisible by four. Then
\[
    \Rcyc(\Mnest{a_1}, \Mnest{a_2}, \ldots, \Mnest{a_k}) = 2 + \sum_{j=1}^k (a_j - 2) .
\]
\end{theorem}

Kucheriya, Petr and Yan \cite{KuPetrYan2026} resolved the case when $k = 2$ and both $a_1$ and $a_2$ are divisible by four, thus completing the determination of the two-color cyclic Ramsey numbers of nested matchings.

\begin{theorem}[{\cite[Theorem~3.5]{KuPetrYan2026}}]\label{thm:two_colors}
For any $a_1, a_2 \geqslant 4$ divisible by four, we have
\[
    \Rcyc(\Mnest{a_1}, \Mnest{a_2}) = a_1 + a_2 - 3 .
\]
\end{theorem}

The case $a_1 = a_2 = \cdots = a_k = 4$ was recently settled by Fabila-Monroy, Jonsson, Valtr and Wood~\cite{FabJonValWo2026} in a different setting. Namely, they determined the minimum number of convex thrackles whose union is the complete graph $K_n$, for any $n \in \mathbb{N}$, where a \emph{convex thrackle} is a convex geometric graph that contains no copy of $\Mnest{4}$ with the same cyclic order of the vertices. Their result is equivalent to the following theorem.

\begin{theorem}[{\cite[Theorem~1]{FabJonValWo2026}}]\label{thm:all_four}
For any $k \in \mathbb{N}$, we have
\[
    \Rcyc(\underbrace{\Mnest{4}, \Mnest{4}, \ldots, \Mnest{4}}_{k \text{ times}}) = k + 1 + \left\lfloor \frac{1 + \sqrt{8k + 1}}{2} \right\rfloor .
\]
\end{theorem}

\noindent
We note that bounds on the minimum number of convex thrackles whose union is $K_n$, for any $n \in \mathbb{N}$, had previously been obtained by Araujo, Dumitrescu, Hurtado, Noy and Urrutia \cite{ArauDuHurNoyUrru2005}, and Dujmović and Wood \cite{DujWood2018}.

The problem of determining all the cyclic Ramsey numbers whose arguments are nested matchings was posed in \cite{DamFurMacMe2026}. We completely solve this problem by proving the following theorem, which generalizes Theorems~\ref{thm:at_most_one}--\ref{thm:all_four}.

\begin{theorem}\label{thm:main}
Let $k \in \mathbb{N}$, let $a_1, a_2, \ldots, a_k \geqslant 2$ be even integers, let $\sigma \coloneqq \sum_{j=1}^k (a_j - 2)$, and let $t$ be the number of integers among $a_1, a_2, \ldots, a_k$ that are divisible by four. Then
\[
    \Rcyc(\Mnest{a_1}, \Mnest{a_2}, \ldots, \Mnest{a_k}) = 1 + \left\lfloor \frac{\sigma + 1 + \sqrt{(\sigma + 1)^2 - 4t(t-1)}}{2} \right\rfloor .
\]
\end{theorem}

The remainder of the paper is organized as follows. Section~\ref{sc:preliminaries} introduces the notions and notation needed to prove our main result. In Section~\ref{sc:upper}, we prove the upper bound from Theorem~\ref{thm:main} by partitioning the edge set of a complete graph into the edge sets of graphs that avoid $\Mnest{4}$ or $\Mnest{6}$. Section~\ref{sc:lower} contains the proof of the lower bound, where we construct an explicit edge coloring that avoids the given nested matchings. In Section~\ref{sc:main}, we complete the proof of Theorem~\ref{thm:main} and derive some related results.

\section{Preliminaries}\label{sc:preliminaries}

We consider all graphs to be undirected, simple and finite, with vertex sets of the form $\{0, 1, 2, \ldots, n-1\}$ for some $n \in \mathbb{N}$, where the vertices are cyclically ordered as $0, 1, 2, \ldots, n-1$. With this convention, for any even $n \geqslant 2$, the nested matching $\Mnest{n}$ is the $1$-regular graph of order $n$ in which each vertex $v$ is adjacent to $n - 1 - v$. We denote the vertex set, edge set and order of a graph $G$ by $V(G)$, $E(G)$ and $|G|$, respectively, and we write $K_n$ for the complete graph of order $n \in \mathbb{N}$. For $k \in \mathbb{N}$, a \emph{$k$-edge-coloring} of a graph $G$ is a mapping from $E(G)$ to $\{1, 2, \ldots, k\}$, and for each $j \in \{1, 2, \ldots, k\}$, the \emph{color class} of color $j$ is the spanning subgraph of $G$ comprising the edges of color $j$.

Given $n \in \mathbb{N}$, we define the \emph{circular distance} between any $x, y \in \{0, 1, 2, \ldots, n-1\}$ as $\delta_n(x, y) \coloneqq \min\{(x - y) \bmod n, (y - x) \bmod n\}$. For any $n \in \mathbb{N}$ and $S \subseteq \{1, 2, \ldots, \lfloor \frac{n}{2} \rfloor\}$, the \emph{circulant graph} $\Circ(n, S)$ is the graph of order $n$ in which any two distinct vertices $x$ and $y$ are adjacent if and only if $\delta_n(x, y) \in S$.

For $a \in \mathbb{N}$, we say that a sequence $(x_0, x_1, \ldots, x_{a-1}) \in \mathbb{N}_0^a$ is \emph{cyclically increasing} if at least one of its cyclic shifts $(x_j, x_{j+1}, \ldots, x_{a-1}, x_0, x_1, \ldots, x_{j-1})$, for $j \in \{0, 1, \ldots, a-1\}$, is a strictly increasing sequence. We also consider the empty sequence to be cyclically increasing. Note that every cyclic shift and every subsequence of a cyclically increasing sequence is also cyclically increasing. The following characterization of these sequences, which was given in \cite{DamFurMacMe2026}, is straightforward to prove.

\begin{lemma}[{\cite[Lemma~2.3]{DamFurMacMe2026}}]\label{lemma:cyclic_increasing}
Let $a, n \in \mathbb{N}$ and let $x_0, x_1, \ldots, x_{a-1} \in \{0, 1, 2, \ldots, n-1\}$. Then $(x_0, x_1, \ldots, x_{a-1})$ is cyclically increasing if and only if $(y_0, y_1, \ldots, y_{a-1})$ is strictly increasing, where $y_j \coloneqq (x_j - x_0) \bmod n$ for each $j \in \{0, 1, \ldots, a-1\}$. Moreover, if $(x_0, x_1, \ldots, x_{a-1})$ is cyclically increasing, then $(x_h - x_j) \bmod n = y_h - y_j$ for any $0 \leqslant j < h \leqslant a-1$.
\end{lemma}

Now, let $G$ be a graph. We define a \emph{nested sequence} in $G$ as a cyclically increasing sequence of vertices of $G$ of the form $(x_0, x_1, \ldots, x_{p-1}, y_{p-1}, \ldots, y_1, y_0)$, for some $p \in \mathbb{N}_0$, such that $\{x_j, y_j\} \in E(G)$ for each $j \in \{0, 1, \ldots, p-1\}$. In particular, $(x, y)$ and $(y, x)$ are nested sequences in $G$ for any $\{x, y\} \in E(G)$. Note that if $(x_0, x_1, \ldots, x_{p-1}, y_{p-1}, \ldots, y_1, y_0)$ is a nested sequence in $G$ for some $p \in \mathbb{N}$, then so is its cyclic shift $(y_{p-1}, \ldots, y_1, y_0, x_0, x_1, \ldots, x_{p-1})$, as well as the sequence obtained from it by removing both $x_j$ and $y_j$, for any $j \in \{0, 1, \ldots, p-1\}$.

We define the \emph{nesting number} $\nu(G)$ of a graph $G$ as the maximum $p \in \mathbb{N}_0$ such that there exists a nested sequence of length $2p$ in $G$. Note that for any even $a \geqslant 2$, the graph $G$ contains a copy of $\Mnest{a}$ with the same cyclic order of the vertices if and only if $\nu(G) \geqslant \frac{a}{2}$. Therefore, for any $k \in \mathbb{N}$ and any even $a_1, a_2, \ldots, a_k \geqslant 2$, the cyclic Ramsey number $\Rcyc(\Mnest{a_1}, \Mnest{a_2}, \ldots, \Mnest{a_k})$ is the smallest $n \in \mathbb{N}$ such that for every $k$-edge-coloring of $K_n$ with color classes $G_1, G_2, \ldots, G_k$, we have $\nu(G_j) \geqslant \frac{a_j}{2}$ for some $j \in \{1, 2, \ldots, k\}$.

\section{Upper bound}\label{sc:upper}

In this section, we prove the following proposition, which yields the upper bound on the cyclic Ramsey numbers from Theorem~\ref{thm:main}.

\begin{proposition}\label{prop:upper}
Let $k \in \mathbb{N}$, let $a_1, a_2, \ldots, a_k \geqslant 2$ be even integers, let $\sigma \coloneqq \sum_{j=1}^k (a_j - 2)$, and let $t$ be the number of integers among $a_1, a_2, \ldots, a_k$ that are divisible by four. Let $n > t$ and suppose that there exists a $k$-edge-coloring of $K_n$ with color classes $G_1, G_2, \ldots, G_k$ such that $\nu(G_j) < \frac{a_j}{2}$ for each $j \in \{1, 2, \ldots, k\}$. Then
\begin{equation}\label{eq:main_condition}
    n(\sigma + 1 - n) \geqslant t(t - 1) .
\end{equation}
\end{proposition}

The proof of Proposition~\ref{prop:upper} consists of two steps. We first partition the edge set of each color class into the edge sets of graphs with nesting number at most two and, if necessary, one additional graph with nesting number at most one. Afterwards, we bound the number of edges in the graphs of each of these two types. In all such partitions, we allow some of the graphs to have no edges, in which case their nesting number is zero.

The first step is a cyclic analogue of a theorem of Heath and Rosenberg \cite{HeathRo1992} on graphs whose vertices are linearly ordered, where two edges $\{x, y\}$ and $\{x', y'\}$ are nested if $x < x' < y' < y$ or $x' < x < y < y'$. Namely, they proved that for any $p \in \mathbb{N}$, the edge set of any graph without $p + 1$ pairwise nested edges can be partitioned into $p$ sets, none of which contains two nested edges. We now return to the cyclic setting. For a graph $G$ and an edge $\{x, y\}$ of $G$, let $\lambda_G(x, y)$ denote the maximum $p \in \mathbb{N}$ such that there exists a nested sequence of length $2p$ in $G$ whose first element is $x$ and whose last element is $y$. Note that $\lambda_G(x, y)$ and $\lambda_G(y, x)$ may differ. Our first auxiliary result bounds the sum of these two numbers.

\begin{lemma}\label{lemma:lambda_sum}
For any graph $G$ and any $\{x, y\} \in E(G)$, we have $\lambda_G(x, y) + \lambda_G(y, x) \leqslant \nu(G) + 1$.
\end{lemma}

\begin{proof}
Let $p_1 \coloneqq \lambda_G(x, y)$ and $p_2 \coloneqq \lambda_G(y, x)$, and let
\[
    (x_0, x_1, \ldots, x_{p_1-1}, y_{p_1-1}, \ldots, y_1, y_0) \qquad \text{and} \qquad (y'_0, y'_1, \ldots, y'_{p_2-1}, x'_{p_2-1}, \ldots, x'_1, x'_0)
\]
be nested sequences in $G$ such that $x_0 = x'_0 = x$ and $y_0 = y'_0 = y$. The latter sequence has the cyclic shift $(x'_0, y'_0, y'_1, \ldots, y'_{p_2-1}, x'_{p_2-1}, \ldots, x'_1)$, which is also cyclically increasing. Let $f(v) \coloneqq (v - x) \bmod |G|$ for each $v \in V(G)$. By Lemma~\ref{lemma:cyclic_increasing}, we have
\[
    f(x_0) < f(x_1) < \cdots < f(x_{p_1-1}) < f(y_{p_1-1}) < \cdots < f(y_1) < f(y_0)
\]
and
\[
    f(y'_0) < f(y'_1) < \cdots < f(y'_{p_2-1}) < f(x'_{p_2-1}) < \cdots < f(x'_1) .
\]
From $y_0 = y'_0$ and Lemma~\ref{lemma:cyclic_increasing}, we conclude that the sequence
\[
    (x_0, x_1, \ldots, x_{p_1-1}, y_{p_1-1}, \ldots, y_1, y_0, y'_1, y'_2, \ldots, y'_{p_2-1}, x'_{p_2-1}, \ldots, x'_2, x'_1)
\]
is cyclically increasing. Therefore, its cyclic shift
\[
    (x'_{p_2-1}, \ldots, x'_2, x'_1, x_0, x_1, \ldots, x_{p_1-1}, y_{p_1-1}, \ldots, y_1, y_0, y'_1, y'_2, \ldots, y'_{p_2-1})
\]
is a nested sequence of length $2(p_1 + p_2 - 1)$ in $G$, which gives $p_1 + p_2 - 1 \leqslant \nu(G)$.
\end{proof}

\noindent
Our second auxiliary result concerns nested sequences of length four.

\begin{lemma}\label{lemma:lambda_nested}
Let $G$ be a graph and let $(x', x, y, y')$ be a nested sequence in $G$. Then $\lambda_G(x', y') \geqslant \lambda_G(x, y) + 1$.
\end{lemma}

\begin{proof}
Let $p \coloneqq \lambda_G(x, y)$ and let $(x_0, x_1, \ldots, x_{p-1}, y_{p-1}, \ldots, y_1, y_0)$ be a nested sequence in $G$ such that $x_0 = x$ and $y_0 = y$. Let $f(v) \coloneqq (v - x) \bmod |G|$ for each $v \in V(G)$. By Lemma~\ref{lemma:cyclic_increasing}, we have
\[
    f(x_0) < f(x_1) < \cdots < f(x_{p-1}) < f(y_{p-1}) < \cdots < f(y_1) < f(y_0).
\]
The sequence $(x, y, y', x')$ is a cyclic shift of $(x', x, y, y')$, so Lemma~\ref{lemma:cyclic_increasing} also gives $f(y_0) < f(y') < f(x')$. Hence, the sequence $(x_0, x_1, \ldots, x_{p-1}, y_{p-1}, \ldots, y_1, y_0, y', x')$ is cyclically increasing by Lemma~\ref{lemma:cyclic_increasing}. Therefore, its cyclic shift $(x', x_0, x_1, \ldots, x_{p-1}, y_{p-1}, \ldots, y_1, y_0, y')$ is a nested sequence of length $2(p + 1)$ in $G$, so $\lambda_G(x', y') \geqslant p + 1$.
\end{proof}

We can now prove the following proposition, which completes the first step of the proof of Proposition~\ref{prop:upper}.

\begin{proposition}\label{prop:decomposition}
Let $r \in \mathbb{N}_0$ and $\varepsilon \in \{0, 1\}$, and let $G$ be a graph such that $\nu(G) \leqslant 2r + \varepsilon$. Then $E(G)$ can be partitioned into the edge sets of $r + \varepsilon$ graphs $G_1, G_2, \ldots, G_{r + \varepsilon}$ of order $|G|$ such that $\nu(G_j) \leqslant 2$ for each $j \in \{1, 2, \ldots, r\}$, and $\nu(G_{r+1}) \leqslant 1$ if $\varepsilon = 1$.
\end{proposition}

\begin{proof}
For each $j \in \{1, 2, \ldots, r + \varepsilon\}$, let $G_j$ be the graph of order $|G|$ whose edge set consists of all $\{x, y\} \in E(G)$ such that $\min\{\lambda_G(x, y), \lambda_G(y, x)\} = j$. By Lemma~\ref{lemma:lambda_sum}, we have $\lambda_G(x, y) + \lambda_G(y, x) \leqslant 2r + \varepsilon + 1$ for each $\{x, y\} \in E(G)$. This gives $1 \leqslant \min\{\lambda_G(x, y), \lambda_G(y, x)\} \leqslant r + \varepsilon$, so the edge sets of $G_1, G_2, \ldots, G_{r + \varepsilon}$ partition $E(G)$.

By way of contradiction, suppose that $\nu(G_j) \geqslant 3$ for some $j \in \{1, 2, \ldots, r + \varepsilon\}$. Then there exists a nested sequence $(x_0, x_1, x_2, y_2, y_1, y_0)$ in $G_j$, so $(x_1, x_2, y_2, y_1)$ and $(y_1, y_0, x_0, x_1)$ are also nested sequences in $G$. Hence, Lemma~\ref{lemma:lambda_nested} yields
\[
    \lambda_G(x_1, y_1) \geqslant \lambda_G(x_2, y_2) + 1 \geqslant j + 1 \qquad \text{and} \qquad \lambda_G(y_1, x_1) \geqslant \lambda_G(y_0, x_0) + 1 \geqslant j + 1 ,
\]
which contradicts $\min\{\lambda_G(x_1, y_1), \lambda_G(y_1, x_1)\} = j$. Therefore, $\nu(G_j) \leqslant 2$ for each $j \in \{1, 2, \linebreak \ldots, r + \varepsilon\}$.

It remains to prove that $\nu(G_{r+1}) \leqslant 1$ if $\varepsilon = 1$. Thus, we can assume that $\varepsilon = 1$. For any $\{x, y\} \in E(G_{r+1})$, we have $\min\{\lambda_G(x, y), \lambda_G(y, x)\} = r + 1$ and $\lambda_G(x, y) + \lambda_G(y, x) \leqslant 2r + 2$, hence $\lambda_G(x, y) = \lambda_G(y, x) = r + 1$. If there were a nested sequence $(x_0, x_1, y_1, y_0)$ in $G_{r+1}$, then Lemma~\ref{lemma:lambda_nested} would give $r + 1 = \lambda_G(x_0, y_0) \geqslant \lambda_G(x_1, y_1) + 1 = r + 2$, yielding a contradiction.
\end{proof}

We proceed to the second step, which relies on two known bounds. The first one was proved by Kucheriya, Petr and Yan \cite{KuPetrYan2026}, and it was also obtained in \cite{DamFurMacMe2026}. A weaker form of this bound was proved much earlier by Kupitz; see \cite{CherPolSa2022}.

\begin{lemma}[{\cite[Proposition~3.2]{KuPetrYan2026}}]\label{lemma:nested_turan}
For any $n \in \mathbb{N}$ and any graph $G$ of order $n$, we have $|E(G)| \leqslant \nu(G) \, n$.
\end{lemma}

The second bound concerns unions of graphs with nesting number at most one, and it was recently proved by Fabila-Monroy, Jonsson, Valtr and Wood \cite{FabJonValWo2026}.

\begin{lemma}[{\cite[Lemma~4]{FabJonValWo2026}}]\label{lemma:union}
Let $n \in \mathbb{N}$ and $t \in \{0, 1, 2, \ldots, n-1\}$, and let $G_1, G_2, \ldots, G_t$ be graphs of order $n$ such that $\nu(G_j) \leqslant 1$ for each $j \in \{1, 2, \ldots, t\}$. Then $\big| \bigcup_{j=1}^t E(G_j) \big| \leqslant tn - \binom{t}{2}$.
\end{lemma}

We note that Lemma~\ref{lemma:union} was originally stated in \cite{FabJonValWo2026} for $n \geqslant 3$ and $t \leqslant n - 3$. The bound trivially holds for $n \leqslant 2$, while for $n \geqslant 3$ and $t \in \{n - 2, n - 1\}$, it follows from $tn - \binom{t}{2} \geqslant \binom{n}{2}$. We are now ready to prove Proposition~\ref{prop:upper}.

\begin{proof}[Proof of Proposition~\ref{prop:upper}]
For each $j \in \{1, 2, \ldots, k\}$, let $r_j \in \mathbb{N}_0$ and $\varepsilon_j \in \{0, 1\}$ be such that $\frac{a_j}{2} - 1 = 2r_j + \varepsilon_j$. The equality $\varepsilon_j = 1$ holds for precisely those $j \in \{1, 2, \ldots, k\}$ for which $a_j$ is divisible by four, so $\sum_{j=1}^k \varepsilon_j = t$. Let $r \coloneqq \sum_{j=1}^k r_j$. Then $\sigma = \sum_{j=1}^k (4r_j + 2\varepsilon_j) = 4r + 2t$.

For each $j \in \{1, 2, \ldots, k\}$, we have $\nu(G_j) \leqslant 2r_j + \varepsilon_j$. By applying Proposition~\ref{prop:decomposition} to each of the color classes $G_1, G_2, \ldots, G_k$, we conclude that $E(K_n)$ can be partitioned into the edge sets of $r$ graphs with nesting number at most two and $t$ graphs with nesting number at most one. By Lemma~\ref{lemma:nested_turan}, each of the former $r$ graphs has at most $2n$ edges. By Lemma~\ref{lemma:union}, the latter $t$ graphs have at most $tn - \binom{t}{2}$ edges in total. Hence,
\[
    \binom{n}{2} \leqslant 2rn + tn - \binom{t}{2} = \frac{\sigma n - t(t-1)}{2} ,
\]
which is equivalent to \eqref{eq:main_condition}.
\end{proof}

\section{Lower bound}\label{sc:lower}

In the present section, we prove that the necessary condition from Proposition~\ref{prop:upper} is also sufficient. This yields the lower bound on the cyclic Ramsey numbers from Theorem~\ref{thm:main}.

\begin{proposition}\label{prop:lower}
Let $k \in \mathbb{N}$, let $a_1, a_2, \ldots, a_k \geqslant 2$ be even integers, let $\sigma \coloneqq \sum_{j=1}^k (a_j - 2)$, and let $t$ be the number of integers among $a_1, a_2, \ldots, a_k$ that are divisible by four. Let $n > t$ be such that \eqref{eq:main_condition} holds. Then there exists a $k$-edge-coloring of $K_n$ with color classes $G_1, G_2, \ldots, G_k$ such that $\nu(G_j) < \frac{a_j}{2}$ for each $j \in \{1, 2, \ldots, k\}$.
\end{proposition}

We construct the $k$-edge-coloring from Proposition~\ref{prop:lower} in two steps. Similarly to the constructions from \cite{BaDamSteSto2026, DamFurMacMe2026, KuPetrYan2026}, we first partition $E(K_n)$ into the edge sets of circulant graphs with nesting number at most two and, if $t \geqslant 1$, one additional circulant graph, whose edge set we further partition into the edge sets of $t$ graphs with nesting number at most one. In the second step, we color the edges of $K_n$ accordingly. The following lemma shows how the nesting number behaves when the edges of several graphs receive the same color.

\begin{lemma}\label{lemma:sum}
Let $n \in \mathbb{N}$ and $r \in \mathbb{N}_0$, and let $G, G_1, G_2, \ldots, G_r$ be graphs of order $n$ such that $E(G) = \bigcup_{j=1}^r E(G_j)$. Then $\nu(G) \leqslant \sum_{j=1}^r \nu(G_j)$.
\end{lemma}

\begin{proof}
Let $p \coloneqq \nu(G)$ and let $(x_0, x_1, \ldots, x_{p-1}, y_{p-1}, \ldots, y_1, y_0)$ be a nested sequence in $G$. For each $j \in \{1, 2, \ldots, r\}$, by removing $x_h$ and $y_h$ from this sequence for all $h \in \{0, 1, \ldots, p-1\}$ with $\{x_h, y_h\} \notin E(G_j)$, we obtain a nested sequence in $G_j$, so at most $\nu(G_j)$ of the edges $\{x_0, y_0\}, \{x_1, y_1\}, \ldots, \{x_{p-1}, y_{p-1}\}$ belong to $E(G_j)$. Hence, $p \leqslant \sum_{j=1}^r \nu(G_j)$.
\end{proof}

The next lemma, which is a direct consequence of a more general result from \cite{DamFurMacMe2026}, gives the circulant graphs with nesting number at most two that we use.

\begin{lemma}[{\cite[Lemma~4.2]{DamFurMacMe2026}}]\label{lemma:two_distances}
Let $n \geqslant 4$ and $s \in \{1, 2, \ldots, \lfloor \frac{n}{2} \rfloor - 1\}$. Then the nesting number of $\Circ(n, \{s, s + 1\})$ is at most two.
\end{lemma}

We now turn to the additional circulant graph that appears if $t \geqslant 1$, which has the form $\Circ(n, \{s, s + 1, \ldots, \lfloor \frac{n}{2} \rfloor\})$ for some $s \in \mathbb{N}$. In order to partition its edge set into the edge sets of graphs with nesting number at most one, we refine the technique of Dujmović and Wood~\cite{DujWood2018} and remove the vertices one at a time until the nesting number of the resulting graph is at most one. Namely, in each step, we choose a vertex $x$ and a graph with nesting number at most one that contains all the edges incident with $x$, and we remove the edges of this graph together with the vertex $x$. The graphs obtained in this way are not necessarily circulant, so we introduce the following more general family of graphs.

For any $n \in \mathbb{N}$ and $s_0, s_1, \ldots, s_{n-1} \in \mathbb{N}$, let $F(s_0, s_1, \ldots, s_{n-1})$ be the graph of order $n$ in which any two distinct vertices $x$ and $y$ are adjacent if and only if
\[
    (y - x) \bmod n \geqslant s_x \qquad \text{and} \qquad (x - y) \bmod n \geqslant s_y .
\]
In particular, for any $n, s \in \mathbb{N}$, we have
\[
    F(\underbrace{s, s, \ldots, s}_{n \text{ times}}) = \Circ(n, \{s, s + 1, \ldots, \lfloor \tfrac{n}{2} \rfloor\}) .
\]
For $n \in \mathbb{N}$, we say that a sequence $(s_0, s_1, \ldots, s_{n-1}) \in \mathbb{N}^n$ is \emph{balanced} if $s_0 \leqslant s_1 \leqslant \cdots \leqslant s_{n-1} \leqslant s_0 + 1$. We need the following result on balanced sequences.

\begin{lemma}\label{lemma:stop}
Let $n \in \mathbb{N}$ and let $(s_0, s_1, \ldots, s_{n-1})$ be a balanced sequence. If the graph $F(s_0, s_1, \linebreak \ldots, s_{n-1})$ has nesting number at least two, then $n \geqslant 2s_0 + 2$ and $\sum_{j=0}^{n-1} s_j < \binom{n}{2}$.
\end{lemma}

\begin{proof}
Suppose that $\nu\big( F(s_0, s_1, \ldots, s_{n-1}) \big) \geqslant 2$. Then there exists a nested sequence $(x, x', y', y)$ in $F(s_0, s_1, \ldots, s_{n-1})$. Lemma~\ref{lemma:cyclic_increasing} implies that
\begin{equation}\label{eq:four_parts}
    (x' - x) \bmod n + (y' - x') \bmod n + (y - y') \bmod n + (x - y) \bmod n = n .
\end{equation}
Since $\{x, y\}$ and $\{x', y'\}$ are edges of $F(s_0, s_1, \ldots, s_{n-1})$, we have $(y' - x') \bmod n \geqslant s_{x'} \geqslant s_0$ and $(x - y) \bmod n \geqslant s_y \geqslant s_0$. The remaining two summands in \eqref{eq:four_parts} are positive, so $n \geqslant 2s_0 + 2$.

By way of contradiction, suppose that $\sum_{j=0}^{n-1} s_j \geqslant \binom{n}{2}$. Let $q$ be the number of indices $j \in \{0, 1, \ldots, n-1\}$ such that $s_j = s_0$. Then $q \geqslant 1$ and $\sum_{j=0}^{n-1} s_j = n(s_0 + 1) - q$, hence
\begin{equation}\label{eq:minimum_count}
    q \leqslant n(s_0 + 1) - \binom{n}{2}.
\end{equation}
This gives $\frac{n-1}{2} < s_0 + 1$, i.e., $n \leqslant 2s_0 + 2$. Therefore, $n = 2s_0 + 2$, and \eqref{eq:four_parts} implies that $(x' - x) \bmod n = (y - y') \bmod n = 1$, $(y' - x') \bmod n = s_{x'} = s_0$ and $(x - y) \bmod n = s_y = s_0$. Thus, $(y - x') \bmod n = s_0 + 1 = \frac{n}{2}$, so $|y - x'| = \frac{n}{2}$. On the other hand, \eqref{eq:minimum_count} yields $q \leqslant n \cdot \frac{n}{2} - \frac{n(n-1)}{2} = \frac{n}{2}$. The sequence $(s_0, s_1, \ldots, s_{n-1})$ is balanced, so $s_j = s_0$ holds if and only if $j \in \{0, 1, \ldots, q-1\}$. From $s_{x'} = s_y = s_0$, we obtain $|y - x'| \leqslant q - 1 < \frac{n}{2}$, yielding a contradiction.
\end{proof}

The next lemma shows that if a graph corresponds to a balanced sequence, then we can remove a suitably chosen vertex so that the resulting graph also corresponds to a balanced sequence.

\begin{lemma}\label{lemma:step}
Let $n, q \in \mathbb{N}$ and let $(s_0, s_1, \ldots, s_{n-1})$ be a balanced sequence with $s_0 = q$ such that the graph $F(s_0, s_1, \ldots, s_{n-1})$ has nesting number at least two. Then $n \geqslant 2q + 2$ and
\begin{equation}\label{eq:new_sequence}
    (s_{q+1}, s_{q+2}, \ldots, s_{n-1}, s_1 + 1, s_2 + 1, \ldots, s_q + 1)
\end{equation}
is a balanced sequence with $n - 1$ elements, whose sum equals $\sum_{j=0}^{n-1} s_j$. Moreover, there exists a spanning subgraph $G$ of $F(s_0, s_1, \ldots, s_{n-1})$ with $\nu(G) \leqslant 1$ that satisfies the following two properties.
\begin{enumerate}[label=\textbf{(\arabic*)}]
    \item The graph $G$ contains all the edges of $F(s_0, s_1, \ldots, s_{n-1})$ incident with $q$.

    \item By removing the edges of $G$ and the vertex $q$ from $F(s_0, s_1, \ldots, s_{n-1})$, and then relabeling the vertices $q + 1, q + 2, \ldots, n - 1, 0, 1, \ldots, q - 1$ as $0, 1, \ldots, n - 2$, respectively, we obtain the graph $F(s_{q+1}, s_{q+2}, \ldots, s_{n-1}, s_1 + 1, s_2 + 1, \ldots, s_q + 1)$.
\end{enumerate}
\end{lemma}

\begin{proof}
By Lemma~\ref{lemma:stop}, we have $n \geqslant 2q + 2$. The sequence $(s_0, s_1, \ldots, s_{n-1})$ is balanced, so
\[
    s_{q+1} \leqslant s_{q+2} \leqslant \cdots \leqslant s_{n-1} \leqslant s_0 + 1 \leqslant s_1 + 1 \leqslant s_2 + 1 \leqslant \cdots \leqslant s_q + 1 \leqslant s_{q+1} + 1 .
\]
Hence, \eqref{eq:new_sequence} is a balanced sequence, and its sum equals $\sum_{j=1}^{n-1} s_j + q = \sum_{j=0}^{n-1} s_j$.

Let $H_1 \coloneqq F(s_0, s_1, \ldots, s_{n-1})$ and $H_2 \coloneqq F(s_{q+1}, s_{q+2}, \ldots, s_{n-1}, s_1 + 1, s_2 + 1, \ldots, s_q + 1)$. For each $x \in \{0, 1, \ldots, q\}$, we define $f(x) \coloneqq x + s_x$. Then
\[
    q = f(0) < f(1) < \cdots < f(q) \leqslant 2q + 1 \leqslant n - 1 .
\]
We denote by $P$ the set comprising the pairs of integers:
\begin{enumerate}[label=\textbf{(\roman*)}]
    \item $(x, y)$ for $x \in \{0, 1, \ldots, q-1\}$ and $f(x) \leqslant y \leqslant f(x+1)$; and
    \item $(q, y)$ for $f(q) \leqslant y \leqslant n - 1$.
\end{enumerate}
Let $G$ be the spanning subgraph of $H_1$ comprising the edges $\{x, y\} \in E(H_1)$ such that $x < y$ and $(x, y) \in P$.

We claim that $\nu(G) \leqslant 1$. By way of contradiction, suppose that there exists a nested sequence $(x, x', y', y)$ in $G$. Its cyclic shift $(y', y, x, x')$ is also a nested sequence in $G$, so we can assume without loss of generality that $x < x' < y' < y$ or $x' < y' < y < x$. In both cases, we have $(x', y') \in P$. If $x < x' < y' < y$, then $(x, y) \in P$, hence $y \leqslant f(x + 1) \leqslant f(x') \leqslant y'$. If $x' < y' < y < x$, then $(y, x) \in P$, hence $y \leqslant q = f(0) \leqslant f(x') \leqslant y'$. Either way, we obtain $y \leqslant y'$, yielding a contradiction.

It remains to prove that $G$ satisfies properties \textbf{(1)} and \textbf{(2)}. For any $x, y \in \{0, 1, \ldots, n-1\}$ with $x < y$, we have $\{x, y\} \in E(H_1)$ if and only if
\begin{equation}\label{eq:adjacency}
    y - x \geqslant s_x \qquad \text{and} \qquad n - (y - x) \geqslant s_y .
\end{equation}
To prove property~\textbf{(1)}, let $x$ be a vertex adjacent to $q$ in $H_1$. If $x < q$, then \eqref{eq:adjacency} gives $q - x \geqslant s_x \geqslant q$, so $x = 0$. Since $f(0) = q < f(1)$, we have $(0, q) \in P$, hence $\{0, q\} \in E(G)$. If $x > q$, then \eqref{eq:adjacency} gives $x \geqslant q + s_q = f(q)$. Therefore, $(q, x) \in P$ and $\{q, x\} \in E(G)$. We conclude that $G$ satisfies property~\textbf{(1)}.

We proceed to property~\textbf{(2)}. For each $x \in \{0, 1, \ldots, n-1\} \setminus \{q\}$, let $\varphi(x)$ denote the new label of $x$. In other words, we have $\varphi(x) = x - q - 1$ if $x > q$, and $\varphi(x) = n - q - 1 + x$ if $x < q$. We need to show that for any $x, y \in \{0, 1, \ldots, n-1\} \setminus \{q\}$ with $x < y$, we have $\{x, y\} \in E(H_1) \setminus E(G)$ if and only if $\{\varphi(x), \varphi(y)\} \in E(H_2)$. We consider the following three cases.

\medskip
\noindent \textbf{Case 1:} $x < y < q$.

In this case, we have $y - x < q \leqslant s_x$, so $\{x, y\} \notin E(H_1)$. On the other hand, we have $\varphi(y) - \varphi(x) = y - x < q$, while the element of \eqref{eq:new_sequence} that corresponds to $\varphi(x)$ is $s_{x+1} + 1 > q$. Thus, $\{\varphi(x), \varphi(y)\} \notin E(H_2)$, and the desired equivalence follows.

\medskip
\noindent \textbf{Case 2:} $q < x < y$.

In this case, we have $(x, y) \notin P$, so we need to prove that $\{x, y\} \in E(H_1)$ if and only if $\{\varphi(x), \varphi(y)\} \in E(H_2)$. We have $\varphi(y) - \varphi(x) = y - x$, and the elements of \eqref{eq:new_sequence} that correspond to $\varphi(x)$ and $\varphi(y)$ are $s_x$ and $s_y$, respectively. Therefore, $\{\varphi(x), \varphi(y)\} \in E(H_2)$ if and only if $y - x \geqslant s_x$ and $n - 1 - (y - x) \geqslant s_y$. From $y - x \leqslant n - 1 - (q + 1)$, we obtain $n - 1 - (y - x) \geqslant q + 1 \geqslant s_y$. Hence, the second inequality in \eqref{eq:adjacency} and the inequality $n - 1 - (y - x) \geqslant s_y$ both hold, and the desired equivalence follows.

\medskip
\noindent \textbf{Case 3:} $x < q < y$.

In this case, we have $\varphi(x) - \varphi(y) = n - (y - x)$, and the elements of \eqref{eq:new_sequence} that correspond to $\varphi(x)$ and $\varphi(y)$ are $s_{x+1} + 1$ and $s_y$, respectively. Therefore, $\{\varphi(x), \varphi(y)\} \in E(H_2)$ if and only if $n - (y - x) \geqslant s_y$ and $(n - 1) - \big( n - (y - x) \big) \geqslant s_{x+1} + 1$. The latter inequality is equivalent to $y \geqslant x + s_{x+1} + 2$, i.e., $y > f(x+1)$. On the other hand, \eqref{eq:adjacency} and the definition of $G$ imply that $\{x, y\} \in E(H_1) \setminus E(G)$ if and only if $n - (y - x) \geqslant s_y$, $y \geqslant f(x)$ and $(x, y) \notin P$. The last two conditions hold if and only if $y > f(x+1)$, so the desired equivalence follows.
\end{proof}

\noindent
By repeatedly applying Lemma~\ref{lemma:step}, we obtain the following result.

\begin{lemma}\label{lemma:balanced_partition}
Let $n \in \mathbb{N}$ and $t \in \{1, 2, \ldots, n\}$, and let $(s_0, s_1, \ldots, s_{n-1})$ be a balanced sequence such that $\sum_{j=0}^{n-1} s_j \geqslant \binom{n - t + 1}{2}$. Then the edge set of $F(s_0, s_1, \ldots, s_{n-1})$ can be partitioned into the edge sets of $t$ graphs of order $n$ whose nesting numbers are at most one.
\end{lemma}

\begin{proof}
We carry out the proof by induction on $t$. Let $H_1 \coloneqq F(s_0, s_1, \ldots, s_{n-1})$. If $t = 1$, then $\sum_{j=0}^{n-1} s_j \geqslant \binom{n}{2}$, so Lemma~\ref{lemma:stop} implies that $\nu(H_1) \leqslant 1$, and the result follows. Suppose that $t \geqslant 2$ and that the statement holds for $t - 1$. If $\nu(H_1) \leqslant 1$, then the partition of $E(H_1)$ into itself and $t - 1$ empty sets has the desired form, which completes the proof in this case. Otherwise, let $q \coloneqq s_0$ and $H_2 \coloneqq F(s_{q+1}, s_{q+2}, \ldots, s_{n-1}, s_1 + 1, s_2 + 1, \ldots, s_q + 1)$, and let $G$ be the spanning subgraph of $H_1$ from Lemma~\ref{lemma:step}.

By Lemma~\ref{lemma:step}, the sequence \eqref{eq:new_sequence} is a balanced sequence with $n - 1$ elements and the same sum as $(s_0, s_1, \ldots, s_{n-1})$. We also have $t - 1 \in \{1, 2, \ldots, n-1\}$ and
\[
    \sum_{j=0}^{n-1} s_j \geqslant \binom{n - t + 1}{2} = \binom{(n - 1) - (t - 1) + 1}{2} .
\]
By the induction hypothesis, $E(H_2)$ can be partitioned into the edge sets of $t - 1$ graphs of order $n - 1$ with nesting number at most one. By Lemma~\ref{lemma:step}(1), no edge in $E(H_1) \setminus E(G)$ is incident with $q$. Moreover, the relabeling from Lemma~\ref{lemma:step}(2) preserves the cyclic order of the vertices, so $E(H_1) \setminus E(G)$ can be partitioned into the edge sets of $t - 1$ graphs of order $n$ with nesting number at most one. By adding $E(G)$ to this partition, we obtain a desired partition of $E(H_1)$.
\end{proof}

\noindent
We are now in a position to prove the desired result on edge decompositions of circulant graphs.

\begin{proposition}\label{prop:circulant}
Let $n, s \in \mathbb{N}$, and let $t \in \{0, 1, 2, \ldots, n\}$ be such that $ns \geqslant \binom{n - t + 1}{2}$. Then the edge set of $\Circ(n, \{s, s + 1, \ldots, \lfloor \frac{n}{2} \rfloor\})$ can be partitioned into the edge sets of $t$ graphs of order $n$ whose nesting numbers are at most one.
\end{proposition}

\begin{proof}
If $t = 0$, then $ns \geqslant \binom{n + 1}{2}$ gives $s \geqslant \frac{n + 1}{2} > \lfloor \frac{n}{2} \rfloor$. In this case, $\Circ(n, \{s, s + 1, \ldots, \lfloor \frac{n}{2} \rfloor\})$ has no edges, so the statement trivially holds. Now, suppose that $t \geqslant 1$. The sequence $(s, s, \ldots, s)$ with $n$ elements is balanced and its sum equals $ns$. Since
\[
    F(\underbrace{s, s, \ldots, s}_{n \text{ times}}) = \Circ(n, \{s, s + 1, \ldots, \lfloor \tfrac{n}{2} \rfloor\}) ,
\]
the statement follows from Lemma~\ref{lemma:balanced_partition}.
\end{proof}

Our proof of Proposition~\ref{prop:circulant} uses a refinement of the technique of Dujmović and Wood~\cite{DujWood2018}. For any $n, s \in \mathbb{N}$, they obtained an upper bound on the minimum number of graphs with nesting number at most one whose edge sets partition the edge set of $\Circ(n, \{s, s + 1, \ldots, \lfloor \frac{n}{2} \rfloor\})$. We mention in passing that for $s = 1$, the circulant graph from Proposition \ref{prop:circulant} is $K_n$, and the proposition is equivalent to the upper bound of Fabila-Monroy, Jonsson, Valtr and Wood \cite{FabJonValWo2026} on the minimum number of convex thrackles whose union is $K_n$. However, they proved this bound by using a different construction.

We can now complete the proof of Proposition~\ref{prop:lower}.

\begin{proof}[Proof of Proposition~\ref{prop:lower}]
For each $j \in \{1, 2, \ldots, k\}$, let $r_j \in \mathbb{N}_0$ and $\varepsilon_j \in \{0, 1\}$ be such that $\frac{a_j}{2} - 1 = 2r_j + \varepsilon_j$, and let $r \coloneqq \sum_{j=1}^k r_j$. As in the proof of Proposition~\ref{prop:upper}, we have $\sum_{j=1}^k \varepsilon_j = t$ and $\sigma = 4r + 2t$. From $(4r + t) \big( \sigma + 1 - (4r + t) \big) = (4r + t)(t + 1) \geqslant t(t-1)$, we conclude that \eqref{eq:main_condition} also holds if we replace $n$ with $4r + t$. If $n < 4r + t$, then a desired $k$-edge-coloring of $K_n$ can be obtained by restricting such a coloring of $K_{4r + t}$ to the vertices $0, 1, \ldots, n-1$. Therefore, we can assume that $n \geqslant 4r + t$.

By \eqref{eq:main_condition}, we have
\begin{align*}
    2n(2r + 1) - 2\binom{n - t + 1}{2} &= n(\sigma - 2t + 2) - (n - t + 1)(n - t)\\
    &= n(\sigma + 1 - n) - t(t-1) \geqslant 0 ,
\end{align*}
so $n(2r + 1) \geqslant \binom{n - t + 1}{2}$. By Proposition~\ref{prop:circulant} with $s = 2r + 1$, the edge set of $\Circ(n, \{2r + 1, 2r + 2, \linebreak \ldots, \lfloor \frac{n}{2} \rfloor\})$ can be partitioned into the edge sets of $t$ graphs $H_1, H_2, \ldots, H_t$ with nesting number at most one. Since $2r \leqslant \lfloor \frac{n}{2} \rfloor$, the remaining edges of $K_n$ can be partitioned into the edge sets of the $r$ graphs $\Circ(n, \{1, 2\}), \Circ(n, \{3, 4\}), \ldots, \Circ(n, \{2r - 1, 2r\})$, whose nesting numbers are at most two, by Lemma~\ref{lemma:two_distances}.

We have $\sum_{j=1}^k r_j = r$ and $\sum_{j=1}^k \varepsilon_j = t$. Therefore, we can color the edges of $K_n$ so that for each $j \in \{1, 2, \ldots, k\}$, the edges of color $j$ are precisely the edges of $r_j$ of the graphs $\Circ(n, \{1, 2\}), \Circ(n, \{3, 4\}), \ldots, \Circ(n, \{2r - 1, 2r\})$, and $\varepsilon_j$ of the graphs $H_1, H_2, \ldots, H_t$. By Lemma~\ref{lemma:sum}, the nesting number of the color class of color $j$ is at most $2r_j + \varepsilon_j = \frac{a_j}{2} - 1$, for each $j \in \{1, 2, \ldots, k\}$.
\end{proof}

\section{Main result}\label{sc:main}

In this section, we combine Propositions~\ref{prop:upper} and \ref{prop:lower} to complete the proof of our main result, and then we derive some related results.

\begin{proof}[Proof of Theorem~\ref{thm:main}]
Note that each integer divisible by four among $a_1, a_2, \ldots, a_k$ is at least four, hence $\sigma \geqslant 2t$. The quadratic inequality $z(\sigma + 1 - z) \geqslant t(t-1)$ in $z \in \mathbb{R}$ is equivalent to
\begin{equation}\label{eq:quadratic}
    z^2 - (\sigma + 1)z + t(t-1) \leqslant 0 ,
\end{equation}
so its discriminant is $(\sigma + 1)^2 - 4t(t-1) \geqslant (2t + 1)^2 - 4t(t-1) = 8t + 1 > 0$. Thus, its set of solutions is the interval $[z_1, z_2]$, where
\[
    z_1 \coloneqq \frac{\sigma + 1 - \sqrt{(\sigma + 1)^2 - 4t(t-1)}}{2} \qquad \text{and} \qquad z_2 \coloneqq \frac{\sigma + 1 + \sqrt{(\sigma + 1)^2 - 4t(t-1)}}{2} .
\]
Since $\sigma \geqslant 2t$, the number $t + 1$ is clearly a solution to \eqref{eq:quadratic}, so we have $z_1 \leqslant t + 1 \leqslant \lfloor z_2 \rfloor$.

The integer $1 + \lfloor z_2 \rfloor$ is greater than $t$ and does not belong to $[z_1, z_2]$. Therefore, Proposition~\ref{prop:upper} implies that for every $k$-edge-coloring of $K_{1 + \lfloor z_2 \rfloor}$ with color classes $G_1, G_2, \ldots, G_k$, there exists a $j \in \{1, 2, \ldots, k\}$ such that $\nu(G_j) \geqslant \frac{a_j}{2}$. This gives $\Rcyc(\Mnest{a_1}, \Mnest{a_2}, \ldots, \Mnest{a_k}) \leqslant 1 + \lfloor z_2 \rfloor$. On the other hand, the integer $\lfloor z_2 \rfloor$ is also greater than $t$, but it belongs to $[z_1, z_2]$. By Proposition~\ref{prop:lower}, there exists a $k$-edge-coloring of $K_{\lfloor z_2 \rfloor}$ with color classes $G_1, G_2, \ldots, G_k$ such that $\nu(G_j) < \frac{a_j}{2}$ for each $j \in \{1, 2, \ldots, k\}$. Therefore, $\Rcyc(\Mnest{a_1}, \Mnest{a_2}, \ldots, \Mnest{a_k}) > \lfloor z_2 \rfloor$.
\end{proof}

Theorem~\ref{thm:all_four} follows directly from Theorem~\ref{thm:main} by plugging in $a_1 = a_2 = \cdots = a_k = 4$, while Theorem~\ref{thm:at_most_one} is obtained for $t \in \{0, 1\}$. A similar result can be obtained for $t \in \{2, 3\}$, which generalizes Theorem~\ref{thm:two_colors}.

\begin{corollary}\label{cor:two_or_three}
Let $k \in \mathbb{N}$ and let $a_1, a_2, \ldots, a_k \geqslant 2$ be even integers such that exactly two or three of them are divisible by four. Then
\[
    \Rcyc(\Mnest{a_1}, \Mnest{a_2}, \ldots, \Mnest{a_k}) = 1 + \sum_{j=1}^k (a_j - 2) .
\]
\end{corollary}

\begin{proof}
Let $\sigma$ and $t$ be as in Theorem~\ref{thm:main}. We have $t \in \{2, 3\}$ and $\sigma \geqslant 2t \geqslant t(t-1)$, hence
\[
    (\sigma - 1)^2 = (\sigma + 1)^2 - 4\sigma \leqslant (\sigma + 1)^2 - 4t(t-1) < (\sigma + 1)^2 .
\]
This gives
\[
    \sigma \leqslant \frac{\sigma + 1 + \sqrt{(\sigma + 1)^2 - 4t(t-1)}}{2} < \sigma + 1 ,
\]
so the result follows from Theorem~\ref{thm:main}.
\end{proof}

The same formula holds if the orders are sufficiently large with respect to the number of orders divisible by four. The next corollary can be proved by using the same strategy as in the proof of Corollary~\ref{cor:two_or_three}, so we omit the details.

\begin{corollary}\label{cor:large_orders}
Let $k \in \mathbb{N}$, let $a_1, a_2, \ldots, a_k \geqslant 2$ be even integers, let $\sigma \coloneqq \sum_{j=1}^k (a_j - 2)$, and let $t$ be the number of integers among $a_1, a_2, \ldots, a_k$ that are divisible by four. If $t \geqslant 2$, then $\Rcyc(\Mnest{a_1}, \Mnest{a_2}, \ldots, \Mnest{a_k}) = \sigma + 1$ holds if and only if $\sigma \geqslant t(t-1)$.
\end{corollary}

We conclude the paper by noting that Lemma~\ref{lemma:union} and Proposition~\ref{prop:circulant} yield the following result on convex thrackles. It extends the result of Fabila-Monroy, Jonsson, Valtr and Wood~\cite{FabJonValWo2026}, which corresponds to the case $s = 1$, and it improves the recursive upper bound obtained by Dujmović and Wood \cite{DujWood2018}.

\begin{corollary}\label{cor:thrackles}
For any $n \geqslant 2$ and $s \in \{1, 2, \ldots, \lfloor \frac{n}{2} \rfloor\}$, the minimum number of convex thrackles whose union is $\Circ(n, \{s, s + 1, \ldots, \lfloor \frac{n}{2} \rfloor\})$ equals $n - \Big\lfloor \sqrt{2ns + \frac{1}{4}} - \frac{1}{2} \Big\rfloor$.
\end{corollary}

\begin{proof}
The convex thrackles are precisely the graphs with nesting number at most one. The graph $G \coloneqq \Circ(n, \{s, s + 1, \ldots, \lfloor \frac{n}{2} \rfloor\})$ has $\binom{n}{2} - n(s - 1)$ edges. Let $t \in \{0, 1, 2, \ldots, n-1\}$. If $G$ is a union of $t$ convex thrackles, then Lemma~\ref{lemma:union} gives $\binom{n}{2} - n(s-1) \leqslant tn - \binom{t}{2}$, which is equivalent to $ns \geqslant \binom{n - t + 1}{2}$. Conversely, if $ns \geqslant \binom{n - t + 1}{2}$, then $G$ is a union of $t$ convex thrackles, by Proposition~\ref{prop:circulant}. Therefore, the required minimum is the smallest $t \in \{0, 1, 2, \ldots, n-1\}$ such that $ns \geqslant \binom{n - t + 1}{2}$, and the result follows by solving this quadratic inequality.
\end{proof}

\section*{Declarations}

\noindent\textbf{Generative AI and AI-assisted technologies.}
The authors used ChatGPT and Claude for mathematical exploration, including the derivation of the proofs, and to assist with the writing and editing of this paper. The mathematical arguments presented in this paper were critically reviewed and verified by the authors, who take full responsibility for its content.

\medskip
\noindent\textbf{Funding.}
This research received no specific funding.

\medskip
\noindent\textbf{Conflict of interest.}
The authors declare that they have no conflict of interest.

\medskip
\noindent\textbf{Data and code availability.}
The results are established by mathematical proofs and do not depend on computational datasets or software.

\end{document}